\documentclass[11pt,reqno]{amsart}

\usepackage[T1]{fontenc}
\usepackage{lmodern,amssymb,microtype}
\usepackage{xcolor}
\usepackage[a4paper,textwidth=15cm,textheight=23.5cm,centering]{geometry}

\usepackage[hidelinks,unicode,
  pdfauthor={Bernhard Krötz and Eitan Sayag},
  pdftitle={Automorphic Sup Norms and Rigidity}]{hyperref}

\newtheorem*{theorem}{Main Theorem}
\newtheorem*{keylemma}{Key Lemma}
\newtheorem*{surfacecor}{Corollary}
\theoremstyle{remark}
\newtheorem*{surfaceremark}{Remark}
\theoremstyle{plain}
\newtheorem{ratnerprelim}{Proposition}[section]
\newtheorem{ratnercor}[ratnerprelim]{Corollary}
\newtheorem*{outlookhecke}{Proposition A}
\newtheorem*{outlookgap}{Theorem B}
\newcommand{\HH}{\mathcal H}
\newcommand{\R}{\mathbb R}

\newcommand{\g}{\mathfrak g}
\DeclareMathOperator{\Ad}{Ad}
\DeclareMathOperator{\PSL}{PSL}
\makeatletter
\renewcommand{\subsection}{\@startsection{subsection}{2}{\z@}%
  {.75\linespacing\@plus.25\linespacing}{-.55em}{\normalfont\itshape}}
\makeatother

\title[Automorphic Sup Norms and Rigidity]{Automorphic Sup Norms and Rigidity}
\author{Bernhard Kr\"otz}
\address{Bernhard Kr\"otz, Institut f\"ur Mathematik, Universit\"at Paderborn,
  Warburger Stra\ss e 100, 33098 Paderborn, Germany}
\email{bkroetz@gmx.de}
\author{Eitan Sayag}
\address{Eitan Sayag, Department of Mathematics, Ben-Gurion University of the Negev,
  P.O. Box 653, Be'er Sheva 8410501, Israel}
\email{sayage@math.bgu.ac.il}
\date{}

\begin{document}

\begin{abstract}
We compare two automorphic realizations of a single nontrivial irreducible
unitary representation of a simple real Lie group. If one automorphic sup
norm dominates the other on the Harish-Chandra module, and smooth vectors
in the dominating realization vanish at infinity, then the two lattices
are commensurable up to conjugacy.
\end{abstract}
\maketitle

\section{Automorphic sup norms}

How large can an $L^2$-normalized Laplace eigenfunction be at a point?
Iwaniec and Sarnak brought this question to
prominence in their work on arithmetic surfaces \cite{IS}. They fixed the
surface and let the eigenvalue vary.

Following Bernstein and Reznikov \cite[\S\,0.5]{BR} (see also \cite{BRsob}), we consider the
sup norm on an entire automorphic representation. We fix the
representation and let the lattice vary. In the spirit of Kac
\cite{Kac} we ask
\begin{center}
\emph{Does the automorphic sup norm determine the lattice?}
\end{center}

Throughout, $G$ denotes a connected noncompact simple real Lie group with
finite centre. We write $\g$ for its Lie algebra and $K<G$ for a maximal compact subgroup.
{Let $\Gamma<G$ be a lattice, put $X=\Gamma\backslash G$ and denote by $m$
the invariant probability measure on $X$. Write $R(g)F(x)=F(xg)$.

Let $(\pi,\HH)$ be a nontrivial irreducible unitary representation of $G$ and let
\[
                 J:\HH\longrightarrow L^2(X,m)
\]
be an isometric $G$-equivariant embedding. For $v\in\HH^\infty$ we identify
$J(v)$ with its unique smooth representative.\footnote{For $D\in U(\g)$,
the universal enveloping algebra of $\g$, equivariance gives
$dR(D)J(v)=J(d\pi(D)v)\in L^2(X,m)$ in the distributional sense.
Since $\Gamma$ is discrete, the vector fields induced by a basis of $\g$
form a smooth frame on $X$. Hence $J(v)\in H^k_{\rm loc}(X)$ for every
nonnegative integer $k$, and local Sobolev embedding gives smoothness.
Uniqueness follows from the full support of $m$.}

On the Harish-Chandra module $V$ of $K$-finite vectors in $\HH$ put
\[
                  p_J(v)=\sup_{x\in X}|J(v)(x)|\qquad(v\in V).
\]
For a topological space $Y$, write $C_b(Y)$ for the bounded continuous
complex-valued functions on $Y$. If $J(V)\subset C_b(X)$, then $p_J$ is a norm on $V$,
the automorphic sup norm $p_{\rm aut}$ of \cite[\S\,1.5]{BGKKS2}.
In general $p_J$ is allowed to take the value $+\infty$.}

{We say that two lattices $\Gamma_1,\Gamma_2<G$ are commensurable
up to conjugacy if for some $g\in G$ the group
$\Gamma_2\cap g^{-1}\Gamma_1g$ has finite index in both $\Gamma_2$
and $g^{-1}\Gamma_1g$.}

Conjugate lattices give $G$-isomorphic quotients. Moreover, an
automorphic realization and its pullback to a finite cover induce the
same sup norm on $V$.

The following theorem strengthens the simple-group case of the question raised in
\cite[\S\,8.5]{BGKKS1}: it requires only one-sided domination of the norms and
also covers noncompact quotients under the hypothesis of vanishing at infinity.

{We consider the following data:
\begin{itemize}
\item $\Gamma_1,\Gamma_2<G$, two lattices; $X_i=\Gamma_i\backslash G$ with their
invariant probability measures $m_i$ ($i=1,2$).

\item $(\pi,\HH)$, a nontrivial irreducible unitary representation of $G$
with Harish-Chandra module $V$.
\item $J_i:\HH\to L^2(X_i,m_i)$ ($i=1,2$), two isometric $G$-equivariant
embeddings, with associated sup-norm functions $p_i=p_{J_i}$ on $V$.
\end{itemize}
Here $C_0(X_i)$ denotes the continuous functions vanishing at infinity.}

\begin{theorem}
{Assume that $J_1(\HH^\infty)\subset C_0(X_1)$.
If there exists $C>0$ such that
\begin{equation}\label{eq:norm-comparison}
                    p_2(v)\le C p_1(v)\qquad(v\in V),
\end{equation}
then $\Gamma_1$ and $\Gamma_2$ are commensurable up to conjugacy.}
\end{theorem}

{The assumption on $J_1(\HH^\infty)$ holds on a compact quotient and,
by rapid decay, for cuspidal realizations in the arithmetic setting of
\cite[Theorem~2.24]{MS}. The comparison in the theorem forces $p_2$ to be finite. The vanishing-at-infinity
hypothesis is used in the weak convergence argument in Section~\ref{sec:ratner-proof}.}

\section{Key Lemma}

{The following lemma isolates the dynamical ingredient of the proof.}

\begin{keylemma}
Let $\Gamma_1,\Gamma_2<G$ be lattices. Put
$X_i=\Gamma_i\backslash G$ with invariant probability measure $m_i$.
Let $F_1\in C_0(X_1)$ have mean zero and let $F_2$ be continuous and
nonzero on $X_2$.
{Suppose that for some $C>0$, for every $n\ge1$ and every
$g_1,\ldots,g_n\in G$, we have}
\begin{equation}\label{sums}
 \left\|\sum_{j=1}^n R(g_j)F_2\right\|_\infty
 \le C\left\|\sum_{j=1}^n R(g_j)F_1\right\|_\infty .
\end{equation}
Then $\Gamma_1$ and $\Gamma_2$ are commensurable up to conjugacy.
\end{keylemma}
Note that \eqref{sums} with $n=1$ and $g_1=e$ forces $F_2$ to be bounded.

\begin{proof}[Proof of the Main Theorem]
{We first extend \eqref{eq:norm-comparison} to $\HH^\infty$, using the
same sup-norm formula for smooth vectors.\footnote{Choose a nonnegative
approximate identity $\kappa_j$ on $K$ consisting of finite sums of matrix
coefficients and normalized by $\int_K\kappa_j(k)\,dk=1$.
For $w\in\HH^\infty$, the vectors $w_j=\int_K\kappa_j(k)\pi(k)w\,dk$
are $K$-finite. By equivariance and uniqueness of the continuous representatives,
$J_i(w_j)(x)=\int_K\kappa_j(k)J_i(w)(xk)\,dk$. Hence
$p_1(w_j)\le p_1(w)$, while $J_2(w_j)(x)\to J_2(w)(x)$ for each $x\in X_2$
by continuity. Applying \eqref{eq:norm-comparison} to $w_j$ and passing to
the limit gives $p_2(w)\le C p_1(w)$.}}

{Fix $0\ne v\in V$ and put $F_i=J_i(v)$. For $g_1,\ldots,g_n\in G$,
the vector $w=\sum_j\pi(g_j)v$ is smooth and, by equivariance,
\[
                  J_i(w)=\sum_{j=1}^n R(g_j)F_i.
\]
Applying the extended inequality \eqref{eq:norm-comparison} to $w$ gives
\eqref{sums}. By hypothesis $F_1\in C_0(X_1)$. Moreover, $F_1$ has mean
zero, since the image of the nontrivial irreducible representation $\pi$
is orthogonal to the constants in $L^2(X_1,m_1)$. Finally, $F_2$ is
continuous and nonzero by smoothness and injectivity of $J_2$.
The Key Lemma applies.}
\end{proof}

{
\begin{surfacecor}
For $i=1,2$, let $S_i$ be a closed connected oriented hyperbolic surface and
$\varphi_i$ a nonconstant Laplace eigenfunction on $S_i$. Denote its lift to
$\mathbb H^2$ by $F_{\varphi_i}$. For every finite configuration
$P=(p_1,\ldots,p_n)$ in $\mathbb H^2$ (allowing repetitions) define
\begin{equation}\label{surface}
 A_{\varphi_i}(P)=\sup_{g\in\operatorname{Isom}^+(\mathbb H^2)}
 \left|\sum_{j=1}^n F_{\varphi_i}(gp_j)\right|.
\end{equation}
If $A_{\varphi_1}(P)=A_{\varphi_2}(P)$ for every $P$, then $S_1$ and $S_2$
admit a common finite Riemannian cover.
\end{surfacecor}
This is an immediate consequence of the Key Lemma, applied to the functions
$\Gamma_i g\mapsto F_{\varphi_i}(go)$ on $\Gamma_i\backslash G$,
where $S_i=\Gamma_i\backslash\mathbb H^2$, $G=\PSL(2,\R)$ and
$o\in\mathbb H^2$ is fixed. These functions have mean zero.
Writing $p_j=g_j o$, equality of the data \eqref{surface} gives
inequality \eqref{sums} with $C=1$.}

{
\begin{surfaceremark}
The conclusion of the corollary cannot be strengthened to isometry.
Let $S=\Lambda\backslash\mathbb H^2$ be the Bolza surface, the smooth
projective model of $y^2=x^5-x$, of genus two. Since
$\Lambda/[\Lambda,\Lambda]\simeq H_1(S,\mathbb Z)\simeq\mathbb Z^4$,
choose an epimorphism $\ell:\Lambda\to\mathbb Z$ and put
\[
  \Gamma_1=\ker(\ell\bmod 2),\qquad \Gamma_2=\ker(\ell\bmod 3).
\]
The corresponding surfaces have genera $3$ and $4$, respectively.
They are not isometric and neither covers the other, by multiplicativity
of the Euler characteristic. They have a common cover of genus $7$
corresponding to $\Gamma_3=\ker(\ell\bmod 6)$.

Pull back a nonconstant eigenfunction on $S$ to both covers. Their lifts
to $\mathbb H^2$ coincide, so the data \eqref{surface} agree. In fact,
the surjective $G$-equivariant projections $\Gamma_i\backslash G\to
\Lambda\backslash G$ preserve the automorphic sup norm on the whole
representation under pullback.
\end{surfaceremark}}

\section{\texorpdfstring{{Ratner's theorem and diagonal averaging}}{Ratner's theorem and diagonal averaging}}
\label{sec:ratner-preliminaries}

{We recall three results from Ratner's theory of unipotent flows.}

\begin{ratnerprelim}[Ratner, right-quotient form]\label{prop:ratner-input}
Let $L$ be a connected real Lie group, $\Lambda<L$ a lattice, and
$x\in\Lambda\backslash L$. {Let $u:\R\to L$ be a one-parameter
subgroup such that $\Ad(u(t))$ is unipotent for every $t\in\R$.}
\begin{enumerate}
\item There is a closed connected subgroup $H<L$ containing $u(\R)$
such that $\overline{xu(\R)}=xH$. This orbit carries an
$H$-invariant probability $m_{xH}$ for which the flow is ergodic.
\item {For fixed $x$, the collection of all subgroups $H<L$
arising in item~(1), as $u$ ranges over all one-parameter subgroups
satisfying the above condition, is countable.}
\item {For every $\Phi\in C_b(\Lambda\backslash L)$, we have}
\[
 \frac1T\int_0^T\Phi(xu(t))\,dt
       \longrightarrow \int_{xH}\Phi\,dm_{xH}.
\]
\end{enumerate}
\end{ratnerprelim}
These are \cite[Theorems~4, 5 and 6, respectively]{RatnerICM};
see also \cite[Theorem~1.1]{RatnerAnn} for countability and
\cite[Theorem~2.1]{RatnerDuke} for equidistribution.

{\begin{ratnercor}[Diagonal averaging]\label{prop:ratner-averaging}
Let \(\Gamma_1,\Gamma_2<G\) be lattices not commensurable up to
conjugacy. With \(X_i=\Gamma_i\backslash G\) and \(m_i\) their invariant
probability measures, there exists a family $(\beta_T)_{T>0}$ of
compactly supported probability measures on $G$ such that for every
$y\in X_1$, $z\in X_2$ and $\Phi\in C_b(X_1\times X_2)$, we have
\begin{equation}\label{eq:ratner-product}
 \lim_{T\to\infty}\int_G\Phi(yg,zg)\,d\beta_T(g)
   =\int_{X_1\times X_2}\Phi\,d(m_1\otimes m_2).
\end{equation}
\end{ratnercor}}

{The density of every diagonal orbit under the noncommensurability hypothesis
follows from Ratner's orbit-closure theorem (cf. Vatsal \cite{Vatsal}; see
\cite[the remarks after Theorem~1.9]{GorodnikOh}). A stronger version of our
corollary, with normalized Haar measures on balls, follows from
\cite[Corollary~9.1]{GorodnikOh}; see also \cite{Oh,GorodnikWeiss}.
Although that result is stated for $C_c$, the convergence extends to $C_b$
since the limiting measure is a probability measure. For completeness we give a
direct proof from Proposition~\ref{prop:ratner-input} in the appendix.}

{
\begin{surfaceremark}
The converse to Corollary~\ref{prop:ratner-averaging} also holds.
Indeed, if the lattices are commensurable up to conjugacy, choose $g\in G$
such that $\Gamma_2\cap g^{-1}\Gamma_1g$ has finite index in both lattices.
The diagonal orbit of $(\Gamma_1g,\Gamma_2)$ projects onto $X_2$ by a finite
covering and is therefore closed. The pushforwards of the measures
$\beta_T$ under the diagonal orbit map at this point are supported on
this proper closed orbit, so they cannot converge to $m_1\otimes m_2$.
\end{surfaceremark}}

\section{\texorpdfstring{{Proof of the Key Lemma}}{Proof of the Key Lemma}}
\label{sec:ratner-proof}

The proof rests on Corollary~\ref{prop:ratner-averaging}.

\begin{proof}
Suppose the lattices are not commensurable up to conjugacy.
Choose \(o_2\in X_2\) with \(F_2(o_2)\ne0\). Multiply \(F_2\)
by \(\overline{F_2(o_2)}/|F_2(o_2)|\) and put
\(\delta=|F_2(o_2)|/2\). {Inequality \eqref{sums} remains valid.} Then
\[
 U=\{z\in X_2:\operatorname{Re}F_2(z)>\delta\}
\]
is an open neighbourhood of \(o_2\). {Put
\[
\mathcal C=\overline{\operatorname{conv}\{R(g)F_1:g\in G,\ o_2g\in U\}},
\]
where the closure is taken in $C_0(X_1)$ with respect to the sup norm.
We shall prove that
\begin{enumerate}
\item[(i)] $\|F\|_\infty\ge\delta/C$ for every $F\in\mathcal C$;
\item[(ii)] $0\in\mathcal C$.
\end{enumerate}
These two assertions yield the desired contradiction.}

{\emph{Verification of (i).} For every $g_1,\ldots,g_n\in G$ with $o_2g_j\in U$,
the real part of $n^{-1}\sum_j F_2(o_2g_j)$ is greater than $\delta$.
By \eqref{sums}, the norm of $n^{-1}\sum_j R(g_j)F_1$ is at least $\delta/C$.
By repeating the $g_j$, we obtain every convex combination with rational
coefficients. Passing to the norm closure proves (i).}

{\emph{Verification of (ii).} We first construct averages $A_T\in\mathcal C$.} Choose \(0\le\chi\in C_c(U)\) with \(\int\chi\,dm_2=1\), and
let \(\beta_T\) be as in Corollary~\ref{prop:ratner-averaging}.
Put \(b_T=\int_G\chi(o_2g)\,d\beta_T(g)\). By
\eqref{eq:ratner-product} with \(1\otimes\chi\), we have \(b_T\to1\).
For \(b_T>0\), define
\[
 A_T=\frac1{b_T}\int_G\chi(o_2g)\,R(g)F_1\,d\beta_T(g).
\]
The probability \(b_T^{-1}\chi(o_2g)\,d\beta_T(g)\) has compact support
in \(\{g:o_2g\in U\}\). Right translation acts strongly continuously
on \(C_0(X_1)\), by uniform approximation by compactly supported
functions. Thus $A_T$ is the Bochner integral of the continuous
$C_0(X_1)$-valued function $g\mapsto R(g)F_1$ against the above probability measure.
It is a norm limit of finite convex combinations of $R(g)F_1$ with $o_2g\in U$,
and hence belongs to $\mathcal C$.

{We next show that $A_T$ converges pointwise to zero.
Applying Corollary~\ref{prop:ratner-averaging} at $(y,o_2)$, with
$\Phi=F_1\otimes\chi\in C_b(X_1\times X_2)$, we obtain}
\(b_T A_T(y)\to (\int F_1\,dm_1)(\int\chi\,dm_2)=0\) at every \(y\).
Since \(b_T\to1\), this gives \(A_T(y)\to0\).

{Finally, we show that $A_T$ converges weakly to zero in $C_0(X_1)$.}
Fix a sequence \(T_k\to\infty\) with \(b_{T_k}>0\). The bound
\(\|A_{T_k}\|_\infty\le\|F_1\|_\infty\) gives convergence against
every finite complex Radon measure by dominated convergence. By Riesz--Markov, this is weak convergence to zero in
\(C_0(X_1)\). A norm-closed convex set is weakly closed by
Hahn--Banach. {Thus $0\in\mathcal C$, which proves (ii).}
\end{proof}

\section*{Outlook}

We announce a refinement of our main theorem and a repulsion phenomenon
concerning automorphic norms, to be treated in \cite{KSfollow}.
Here we assume that both realizations take smooth vectors into $C_0(X_i)$
and that $\pi$ occurs with finite multiplicity in each $L^2(X_i)$.

For a finite orbit $\mathcal O=y\Gamma_2\subset X_1$ define the normalized
Hecke operator by
\[
 T_{\mathcal O}(f)(\Gamma_2h)
  =\frac{1}{|\mathcal O|}\sum_{x\in\mathcal O} f(xh)
 \qquad(f\in C_0(X_1)).
\]
This is well defined since $\Gamma_2$ permutes $\mathcal O$.
Integrating $T_{\mathcal O}(f)$ against $m_2$ amounts to integrating
$f$ against a $G$-invariant probability measure on $X_1$, hence
against $m_1$. By Jensen's inequality, $T_{\mathcal O}$ therefore
extends to a contraction from $L^2(X_1)$ to $L^2(X_2)$.

Write $\mathcal T(\Gamma_1,\Gamma_2)$ for the complex span of these operators and
$\mathcal T(J_1)=\mathcal T(\Gamma_1,\Gamma_2)\circ J_1$.

\begin{outlookhecke}[Hecke correspondences]
There is a constant $C>0$ such that $p_2(v)\le C p_1(v)$ for all
$v\in V$ if and only if $J_2\in\mathcal T(J_1)$. In this case
\[
  \sup_{0\ne v\in V}\frac{p_2(v)}{p_1(v)}
  =\min\left\{\sum_{j=1}^N |c_j|\;\middle|\;
     J_2=\sum_{j=1}^N c_j T_{\mathcal O_j} \circ J_1\right\}.
\]
\end{outlookhecke}

For a fixed lattice,
$\mathcal T(\Gamma,\Gamma)$ is a unital algebra. The two norms are
equivalent exactly when the two realizations generate the same cyclic
module over this algebra.

For a nonnegative bi-invariant Laplacian $\Delta_K$ on $K$, let
$D_\pi=(1+d\pi(\Delta_K))^{1/2}$ on $V$. Define the directed
Sobolev distance by
\[
 d_{\to}(p_2,p_1)
 =\inf\left\{s\ge0\;\middle|\;
     \sup_{0\ne v\in V}\frac{p_2(v)}{p_1(D_\pi^s v)}<\infty\right\}.
\]

{The infimum is finite.\footnote{By continuity of $p_2$ and the
scalar action of the Casimir, for sufficiently large $s$ one has the
$K$-Sobolev estimate $p_2(v)\ll\|D_\pi^s v\|_{\HH}\le p_1(D_\pi^s v)$
for all $v\in V$.}}

\begin{outlookgap}[Sobolev repulsion]
Suppose that $G$ has real rank at least two. There exists $s_0>0$,
depending only on $\Gamma_1,\Gamma_2$ and $\Delta_K$, such that
\[
 d_{\to}(p_2,p_1)<s_0\quad\Longrightarrow\quad
 J_2\in\mathcal T(J_1).
\]
\end{outlookgap}

Together, Proposition A and Theorem B give the dichotomy
$d_{\to}(p_2,p_1)\in\{0\}\cup[s_0,\infty)$:
distance zero means actual domination, without a loss of derivatives.

\appendix
\section{\texorpdfstring{{Proof of the diagonal averaging corollary}}{Proof of the diagonal averaging corollary}}
\label{app:diagonal-averaging}

\begin{proof}[Proof of Corollary~\ref{prop:ratner-averaging}]
{
Put $L=G\times G$ and $D=\{(g,g):g\in G\}$.
Choose a nonzero restricted root vector $Z\in\g$, set
$u_h(t)=h\exp(tZ)h^{-1}$, and fix a compact neighbourhood $B$
of the identity with normalized Haar measure $dh$.

\emph{Step 1: Equidistribution in generic unipotent directions.}
Fix $x=(y,z)\in X_1\times X_2$. We first observe that among the
subgroups $H$ arising in Proposition~\ref{prop:ratner-input} at $x$,
only $L$ can contain $D$. Indeed, the only connected subgroups
containing $D$ are $D$ and $L$, since
$\operatorname{Lie}(L)/\operatorname{Lie}(D)$ is the irreducible
adjoint $D$-module. If $H=D$, then the orbit $xD$ carries a
$D$-invariant probability measure. Writing $y=\Gamma_1a$ and
$z=\Gamma_2b$, we conclude that
$a^{-1}\Gamma_1a\cap b^{-1}\Gamma_2b$ is a lattice in $G$.
Its index in each conjugated lattice is finite, contrary to our
noncommensurability hypothesis.

The $u_h$ are $\Ad$-unipotent flows.
By Proposition~\ref{prop:ratner-input}(1), for a proper limit subgroup $H$
to occur for the diagonal flow $(u_h(t),u_h(t))$, it is necessary that
\[
 (\Ad(h)Z,\Ad(h)Z)\in\operatorname{Lie}(H).
\]
This defines a Haar-null set of $h\in G$: since $H$ does not contain
$D$, a linear functional vanishing on $\operatorname{Lie}(H)$ but
not on $\operatorname{Lie}(D)$ is nonzero on some
$(\Ad(h)Z,\Ad(h)Z)$ (the conjugates of $Z$ span the simple Lie
algebra $\g$). Its value on this pair is a nonzero real analytic function
of $h$. By Proposition~\ref{prop:ratner-input}(2), there are only
countably many possible $H$. Thus $H=L$ for almost every $h$, and
Proposition~\ref{prop:ratner-input}(3) gives
\[
 \frac1T\int_0^T\Phi(yu_h(t),zu_h(t))\,dt
   \longrightarrow \int_{X_1\times X_2}\Phi\,d(m_1\otimes m_2).
\]

\emph{Step 2: Construction of the averaging measures.}
For $T>0$, define $\beta_T$ to be the pushforward
of $dh\,dt/T$ on $B\times[0,T]$ under $(h,t)\mapsto u_h(t)$.
It is a compactly supported probability measure on $G$.
By definition of $\beta_T$,
\[
 \int_G\Phi(yg,zg)\,d\beta_T(g)
 =\int_B\frac1T\int_0^T\Phi(yu_h(t),zu_h(t))\,dt\,dh.
\]
The inner averages converge for almost every $h$ to
$\int\Phi\,d(m_1\otimes m_2)$ and are bounded by $\|\Phi\|_\infty$.
Since $dh$ is a probability measure on $B$,
\eqref{eq:ratner-product} follows by dominated convergence.
The measures $\beta_T$ depend only on $Z$, $B$ and $T$, not on $x$.}
\end{proof}

\medskip
\subsection*{AI disclosure}
The authors used ChatGPT (OpenAI) to develop and check the proofs,
search the literature and prepare the manuscript. They take full
responsibility for the content of the paper.

\bigskip
\end{document}